\documentclass[11pt]{article}
 \usepackage{amsmath,amssymb,amsthm}
  \usepackage{graphicx}
\usepackage{epstopdf}
\usepackage[dvipsnames]{xcolor}
\usepackage{cite}
 \def\draw #1 by #2 (#3){
  \vbox to #2{
    \hrule width #1 height 0pt depth 0pt
    \vfill
    \special{picture #3} 
    }
  }

 \def\scaleddraw #1 by #2 (#3 scaled #4){{
  \dimen0=#1 \dimen1=#2
  \divide\dimen0 by 1000 \multiply\dimen0 by #4
  \divide\dimen1 by 1000 \multiply\dimen1 by #4
  \draw \dimen0 by \dimen1 (#3 scaled #4)}
  }

\newtheorem{theorem}{Theorem}[section]
\newtheorem{example}{Example}
\newtheorem{problem}[example]{Problem}
\newtheorem{defin}[theorem]{Definition}
\newtheorem{lemma}[theorem]{Lemma}

\newtheorem{conjecture}[theorem]{Conjecture}

\newtheorem{nt}{Note}

 \newcommand{\singlespacing}{\let\CS=\@currsize\renewcommand{\baselinestretch}{1}\tiny\CS}
 \newcommand{\oneandahalfspacing}{\let\CS=\@currsize\renewcommand{\baselinestretch}{1.25}\tiny\CS}
 \newcommand{\doublespacing}{\let\CS=\@currsize\renewcommand{\baselinestretch}{1.35}\tiny\CS}

 \newtheorem{rule-def}[theorem]{Rule}

\begin{document}
\baselineskip 16pt
 \newcommand{\la}{\lambda}
 \newcommand{\si}{\sigma}
 \newcommand{\be}{\begin{equation}}
 \newcommand{\ee}{\end{equation}}
 \newcommand{\bea}{\begin{eqnarray}}
 \newcommand{\eea}{\end{eqnarray}}
 
 \newcommand{\cL}{\mathcal L}
\newcommand{\ol}{\overline}
\newcommand{\R}{\mathbb R}
\newcommand{\one}{\mathbf 1}
\newcommand{\dd}{\overline d}

 \begin{center}
 {\Large \bf A Sharp Nordhaus--Gaddum--type Lower Bound for the Normalized Algebraic Connectivity of a Graph}\\

  \vspace{10mm}

 {\large \bf Pei Liu$^{a}$, Shaowei Sun$^{b}$, Kinkar Chandra Das$^{a,}$\footnote{Corresponding author} }

 \vspace{9mm}

 \baselineskip=0.20in
 
$^a${\it Department of Mathematics, Sungkyunkwan University, Suwon 16419, Republic of Korea\/}\\[2mm]
$^b${\it School of Science, Zhejiang University of Science and Technology,\\
 Hangzhou, Zhejiang, 310023, PR China \/}\\[2mm]

  {\rm E-mail:} {\tt liupei2023@g.skku.edu,\,sunshaowei2009@126.com,\,kinkardas2003@gmail.com}
 \vspace{4mm}

 \end{center}

 \baselineskip=0.23in

 \begin{abstract}

Let $G$ be a graph of order $n$ and let $\ol G$ be its complement. Let $\lambda_2$  be the normalized algebraic connectivity (i.e. second smallest normalized Laplacian eigenvalue) of the graph $G$. In this paper, we prove that for any graph of order $n\geq 3$,
\[
   \lambda_2(G)+\lambda_2(\ol G)\ge \frac{2}{n-1},
\]
 and equality holds if and only if $G \cong K_1\vee (2K_s)$ or $G \cong K_1\cup K_{s,\,s}$ with $n=2s+1$.
As a consequence, we obtain a max--type bound for the normalized algebraic connectivity, which strengthens a theorem of {\bf [A Nordhaus–Gaddum problem for the spectral Gap of a graph J. Graph Theory 110 (2) (2025) 132--144]}.

 \vspace{5mm}


 \end{abstract}

 \vspace*{3mm}

 \baselineskip=0.30in

\section{Introduction}

For graph-theoretic terminology not defined here, see~\cite{SD1,West}. For basic properties of spectral graph theory and the normalized Laplacian, see Brouwer and Haemers~\cite{BH} or Chung~\cite{Chung}.

Let $G$ be a graph of order $n$, and let $\ol G$ denote its complement. The normalized Laplacian matrix of $G$ is denoted by $\cL_G$, and its eigenvalues are written as
\[
        0=\lambda_1(G)\le \lambda_2(G)\le \cdots \le \lambda_n(G).
\]
The second smallest normalized Laplacian eigenvalue $\lambda_2(G)$, often referred to as the normalized algebraic connectivity,  is a key parameter for quantifying both the connectivity and expansion properties of a graph.
In particular, it is closely related to isoperimetric quantities such as the graph Cheeger constant, and lower bounds on $\lambda_2(G)$ therefore directly yield spectral information about the graph's connectedness.

Nordhaus--Gaddum--type problems originate from the classical work of
Nordhaus and Gaddum~\cite{NordhausGaddum}, and ask for sharp bounds on
graph parameters involving both a graph and its complement. For a broad survey
of such problems, see Aouchiche and Hansen~\cite{AouchicheHansen}.

For the ordinary Laplacian, the spectra of a graph and its complement are
connected by a simple identity; see, for example, Merris~\cite{Merris}. In
contrast, the normalized Laplacian has no such simple additive relation with
respect to complementation. This makes Nordhaus--Gaddum--type questions for
normalized Laplacian eigenvalues more delicate.

Faught, Kempton, and Knudson~\cite{FKK} initiated the study of Nordhaus--Gaddum--type problems for the normalized Laplacian spectrum and the graph Cheeger constant $h(G)$. They established a Nordhaus--Gaddum--type bound for the Cheeger constant, and then applied
the well-known result $\lambda_2(G)>\frac{h^2(G)}{2}$ \cite{Chung} to obtain the following theorem:
\begin{theorem}{\rm \cite{FKK}} \label{thm-fkk}
Let $G$ be a graph of order $n\geq 2$. Then
 $$\max\Big\{\lambda_2(G),\lambda_2(\overline{G})\Big\}> \frac{2}{n^2}.$$
\end{theorem}

In addition, they proposed the following two related conjectures:
\begin{conjecture}{\rm \cite{FKK}} \label{conj1}
Let $G$ be a graph of order $n\geq 5$. Then
 $$\max\Big\{\lambda_2(G),\lambda_2(\overline{G})\Big\}\geq  \frac{2}{n-1}.$$
Equality holds if and only if $G\cong K_1\vee 2K_s$ or $G\cong K_1\cup K_{s,\,s}$, where $n=2s+1$.
\end{conjecture}

\begin{conjecture}{\rm \cite{FKK}} \label{conj2}
If $G$ and $\overline{G}$ are both connected, then
 $$\lambda_2(G)+\lambda_2(\overline{G})\geq  \frac{2}{\sqrt{n}}.$$
\end{conjecture}

Later, Kim and Madras \cite{KM} constructed an infinite family of connected graphs $G$ such that $\overline{G}$ is connected and
$
\lambda_2(G)+\lambda_2(\overline{G})\leq \frac{16}{n^{3/4}}.
$
This construction disproved Conjecture \ref{conj2}. Moreover, they used the coupling of Markov chains to obtain an improvement of Theorem~\ref{thm-fkk}, which constitutes progress toward Conjecture~\ref{conj1}.

\begin{theorem}{\rm \cite{KM}} \label{thm-km}
Let $G$ be a graph of order $n\geq 2$. Then
 $$\max\Big\{\lambda_2(G),\lambda_2(\overline{G})\Big\}> \frac{3-\sqrt{5}}{8}\frac{1}{n-1}\approx \frac{0.0955}{n-1}.$$
\end{theorem}

Motivated by the above works, we study the sum of the  normalized algebraic connectivity of a graph and its complement. Our main result gives a sharp lower bound for this sum and also determines all extremal graphs.

\begin{theorem}\label{thm:main}
Let $G$ be a graph of order $n\ge 3$. Then
\[
        \lambda_2(G)+\lambda_2(\ol G)\ge \frac{2}{n-1}.
\]
Moreover, equality holds if and only if $G\cong K_1\vee 2K_s$ or $G\cong K_1\cup K_{s,\,s}$ with $n=2s+1$.
\end{theorem}

Theorem~\ref{thm:main} directly implies a result for the normalized algebraic connectivity, which significantly improves upon the results in Theorems \ref{thm-fkk} and \ref{thm-km}.

\begin{theorem}\label{cor:max-strict}
Let $G$ be a graph of order $n\ge 3$. Then
$$ \max\Big\{\lambda_2(G),\lambda_2(\overline{G})\Big\}>\frac{1}{n-1}.$$
\end{theorem}

\begin{proof}
By Theorem~\ref{thm:main}, we have
\begin{equation}
       \max\Big\{\lambda_2(G),\lambda_2(\overline{G})\Big\} \geq \frac{\lambda_2(G)+\lambda_2(\overline{G})}{2}
        \geq \frac{1}{n-1}.\label{sun1}
\end{equation}
It remains to rule out equality. Suppose, to the contrary, that
$\max\Big\{\lambda_2(G),\lambda_2(\overline{G})\Big\}
        =\frac{1}{n-1}.$
By (\ref{sun1}) with Theorem \ref{thm:main}, we have $\lambda_2(G)=\lambda_2(\overline{G})=\frac{1}{n-1}$  and $\{G,\,\overline{G}\}=\{K_1\vee2K_s,\,K_1\cup K_{s,\,s}\}$, a contradiction as $\lambda_2(G)=0$ or $\lambda_2(\overline{G})=0$. Therefore
$ \max\Big\{\lambda_2(G),\lambda_2(\overline{G})\Big\} >  \frac{1}{n-1}.$
\end{proof}

 Moreover, Theorem~\ref{thm:main} also directly yields the following result, which confirms Conjecture~\ref{conj1} in the disconnected case (i.e., when either $G$ or $\overline{G}$ is disconnected).

\begin{theorem}\label{cor:dis-max-strict}
Let $G$ be a graph of order $n\ge 3$. If $G$ or $\overline{G}$ is disconnected, then
$$ \max\{\lambda_2(G),\lambda_2(\overline{G})\} \geq \frac{2}{n-1}.$$
Equality holds  if and only if $G\cong K_1\vee 2K_s$ or $G\cong K_1\cup K_{s,\,s}$, where $n=2s+1$.
\end{theorem}

The rest of the paper is organized as follows. Section~2 collects the notation and auxiliary results needed later. Section~3 proves a sharp lemma for cone graphs, which moreover pinpoints the unique equality case. Section~4 applies these tools to establish Theorem~\ref{thm:main}. The paper ends with a brief conclusion and a proposal of a related question.

\section{Tools}

Given a graph $G$, let $V(G)=\{v_1,\,v_2,\ldots,\,v_n\}$ and $E(G)$ denote its vertex set and edge set, respectively. For a vertex $v_i\in V(G)$, let $d_G(v_i)$ denote its degree in $G$. When the graph is clear from the context, we write $d(v_i)$ instead of $d_G(v_i)$. Let $N_G(v_i)$ denote the neighborhood of $v_i$ in $G$. For vertices $x,y\in V(G)$, let $d_G(x,y)$ denote the distance between $x$ and $y$ in $G$. The diameter of a connected graph $G$ is denoted by $\operatorname{diam}(G)$.
 For a positive integer $t$ and a graph $H$, let $tH$ denote the disjoint union of $t$ copies of $H$. For two disjoint graphs $G$ and $H$, the union is denoted by $G\cup H$, and the join is denoted by $G\vee H$.

\vspace*{2mm}

The following classical theorem, commonly known as the Rayleigh--Ritz theorem, provides a fundamental characterization of the largest eigenvalue of a symmetric matrix.
\begin{lemma}{\rm (Rayleigh-Ritz {\rm\cite{ZH0}})}\label{kk1} If $B$ is a symmetric $n\times n$ matrix with eigenvalues $\rho_n\geq \rho_{n-1}\geq \cdots\geq \rho_1$ then for any ${\bf x}\in \R^n$
 $({\bf x}\neq {\bf 0})$,
 \begin{equation}
 {\bf x}^{T}B{\bf x}\leq \rho_n {\bf x}^{T}{\bf x}\nonumber
 \end{equation}
 with equality holding if and only if ${\bf x}$ is an eigenvector of $B$ corresponding to the largest eigenvalue $\rho_n$.
\end{lemma}

The normalized Laplacian matrix of $G$ is
\[
   \cL_G=I-D^{-1/2}AD^{-1/2},
\]
where $A$ is the adjacency matrix and $D$ is the diagonal degree matrix of $G$. We use the standard convention for isolated vertices.

If $G$ is connected and $f$ is a harmonic eigenfunction corresponding to $\lambda_2(G)$, then
\begin{equation}\label{eq:eigenfunction}
   \lambda_2(G)\,d(v_i)\,f(v_i)=\sum_{v_j:v_iv_j\in E(G)}\Big(f(v_i)-f(v_j)\Big)
\end{equation}
for every $v_i\in V(G)$. We will also use the following Rayleigh quotient:
\begin{equation}\label{eq:rayleigh}
   \lambda_2(G)=
   \min_{\substack{f\not\equiv 0\\ \sum\limits_{v_i\in V(G)}\,d(v_i)\,f(v_i)=0}}
   \frac{\displaystyle\sum_{v_iv_j\in E(G)}\,\Big(f(v_i)-f(v_j)\Big)^2}
        {\displaystyle\sum_{v_i\in V(G)}\,d(v_i)\,f(v_i)^2}.
\end{equation}

\begin{lemma}\label{lem:components}
If $G$ is disconnected, then $\lambda_2(G)=0$.
\end{lemma}

\begin{proof}
The multiplicity of the eigenvalue $0$ of the normalized Laplacian is the number of connected components of $G$.
\end{proof}

\begin{lemma}\label{lem:endpoints}
Let $G$ be a connected graph, and let $f$ be a harmonic eigenfunction corresponding to $\lambda_2(G)$. Let $x$ and $y$ be vertices such that
\[
   f(x)=\max_{v_i\in V(G)}f(v_i)
   \qquad\text{and}\qquad
   f(y)=\min_{v_i\in V(G)}f(v_i).
\]
Put
\[
   M=f(x),\qquad m=f(y),
\]
and
\[
   \alpha=\frac{M}{M-m},\qquad \beta=\frac{-m}{M-m}.
\]
Then $M>0$, $m<0$, $\alpha+\beta=1$, and the following hold.

\begin{enumerate}
\item If $xy\in E(G)$, then
\[
   \lambda_2(G)\ge \frac{1}{d(x)}+\frac{1}{d(y)}.
\]

\item If $d_G(x,y)=2$ and $x,y$ have $c$ common neighbors, then
\[
   \lambda_2(G)\ge \frac{c}{\alpha\,d(x)+\beta\,d(y)}.
\]
\end{enumerate}
\end{lemma}

\begin{proof}
Since $f$ is orthogonal to the degree vector, $f$ has both positive and negative values. Thus $M>0$ and $m<0$.

Suppose first that $xy\in E(G)$. For $x\in V(G)$, from \eqref{eq:eigenfunction}, we get
\[
   \lambda_2(G)\,d(x)\,M
   =\sum_{v_i:xv_i\in E(G)}\,\Big(M-f(v_i)\Big)
   \ge M-m.
\]
Hence $\lambda_2(G)\ge \frac{1}{\alpha\,d(x)}$. Similarly, for $y\in V(G)$, by applying \eqref{eq:eigenfunction}, we obtain
\[
   \lambda_2(G)\,d(y)(-m)
   =\sum_{v_i:yv_i\in E(G)}\,\Big(f(v_i)-m\Big)
   \ge M-m,
\]
and so $\lambda_2(G)\ge \frac{1}{\beta\,d(y)}$. Therefore
\[
   \lambda_2(G)\ge
   \max\left\{\frac{1}{\alpha\,d(x)}, \frac{1}{\beta\, d(y)}\right\}.
\]
Since \(\alpha,\,\beta>0\) and \(\alpha+\beta=1\), we have
\[
\begin{aligned}
\max\left\{
\frac{1}{\alpha\, d(x)},\,\frac{1}{\beta\, d(y)}
\right\}\geq
\alpha\cdot \frac{1}{\alpha\, d(x)}+\beta\cdot \frac{1}{\beta\, d(y)} =\frac{1}{d(x)}+\frac{1}{d(y)}.
\end{aligned}
\]
This proves the first assertion.

Now suppose that $d_G(x,y)=2$, and let $z_1,\dots,z_c$ be the common neighbors of $x$ and $y$. Adding the contributions of these common neighbors in the equations at $x$ and $y$ gives
\[
   \lambda_2(G)\,d(x)\,M+\lambda_2(G)\,d(y)\,(-m)
   \ge \sum_{i=1}^c\Big[\Big(M-f(z_i)\Big)+\Big(f(z_i)-m\Big)\Big]
   =c(M-m).
\]
Dividing by $(M-m)$ yields
\[
   \lambda_2(G)\,\Big(\alpha\,d(x)+\beta\,d(y)\Big)\ge c,
\]
which proves the second assertion.
\end{proof}

For a graph $G$ of order $n$, let $L_G$ denote its ordinary Laplacian matrix. We write the eigenvalues of $L_G$ in nondecreasing order as
$$
0=\mu_1(G)\le \mu_2(G)\le \cdots \le \mu_n(G),
$$
where $\mu_2(G)$ is referred to as algebraic connectivity. We first introduce a well-known Nordhaus--Gaddum--type result for $\mu_2(G)$.

\begin{theorem} {\rm \cite{EinollahzadehKarkhaneei2021}}\label{thm:ordinary-NG}
Let \(G\) be a graph of order \(n\ge 2\). Then
$$
        \mu_2(G)+\mu_2(\overline G)\ge 1.
$$
\end{theorem}

Next, we give an important comparison between the normalized algebraic connectivity and the algebraic connectivity. This comparison will be used later to handle the cone graph case and the case where both $G$ and $\overline G$ are connected.

\begin{lemma}\label{lem:ordinary-to-normalized}
Let $G$ be a connected graph of order $n\ge 3$. Then
\[
        \lambda_2(G)
        \ge
        \frac{2\mu_2(G)}{n-2+\mu_2(G)}.
\]
\end{lemma}

\begin{proof}
Set $N=n-1$, $V(G)=V(\overline G)=\{v_1,\,v_2,\ldots,\,v_n\}$ and put $\mu_2=\mu_2(G)$. Fix a nonzero vector $g\in\R^n$ with
$g\perp\one$. We use the notation
$$ S=\sum_{v_i\in V(G)}\,g_i^2,\qquad
   R=\sum_{v_i\in V(G)}\,d_{\overline G}(v_i)\,g_i^2,\qquad
   E_{\overline G}(g)=
   \sum_{v_iv_j\in E(\overline G)}(g_i-g_j)^2.$$

We first bound $E_{\overline G}(g)$ in two ways. Since $G$ and $\overline G$
are complementary graphs, their ordinary Laplacians satisfy
\[
        L_G+L_{\overline G}=L_{K_n}=nI-J,
\]
where $J$ is the all-one matrix. Let ${\bf u}_2$ be an eigenvector corresponding to the eigenvalue $\mu_2$ of $L_G$. Then $L_G{\bf u}_2=\mu_2{\bf u}_2$. Since $G$ is connected, $\mu_2>0$. Thus two eigenvectors ${\bf u}_2$ and ${\bf 1}$ are orthogonal, that is,  ${\bf u}_2\perp{\bf 1}$. Therefore $J{\bf u}_2=0$, and hence
$$L_{\overline G}{\bf u}_2=(nI-J-L_G){\bf u}_2=\Big(n-\mu_2\Big){\bf u}_2.$$
Thus the largest eigenvalue of $L_{\overline G}$ is
$n-\mu_2$. By Lemma \ref{kk1}, 
$$E_{\overline G}(g)=g^TL_{\overline G}g
        \le (n-\mu_2)S.$$
On the other hand, for every edge $v_iv_j\in E(\overline G)$, the elementary
inequality $(g_i-g_j)^2\le 2g_i^2+2g_j^2$ gives
\begin{align*}
        E_{\overline G}(g)=\sum_{v_iv_j\in E(\overline G)}(g_i-g_j)^2\le
        2\sum_{v_iv_j\in E(\overline G)}(g_i^2+g_j^2)=2\sum_{v_i\in V(G)}\,d_{\overline G}(v_i)\,g_i^2=2R.
\end{align*}
Hence
$$E_{\overline G}(g)\le
        \min\Big\{(n-\mu_2)S,\,2R\Big\}.$$

 \vspace*{3mm}
  \noindent
 ${\bf Claim\,1.}$ Let $T=n-2+\mu_2$. We have
 $$  E_{\overline G}(g)\leq   \left(n-\frac{2N\mu_2}{T}\right)S  +\frac{2\mu_2}{T}R.$$

 \vspace*{3mm}
  \noindent\textbf{Proof of Claim 1.}
By the previous bound, it is enough to show that
$$\left(n-\frac{2N\mu_2}{T}\right)S
        +\frac{2\mu_2}{T}R
        \ge
        \min\Big\{(n-\mu_2)S,\,2R\Big\}.$$
We verify this directly. First suppose that $2R\le (n-\mu_2)S$. Then

\[
\begin{aligned}
\left(n-\frac{2N\mu_2}{T}\right)S
 +\frac{2\mu_2}{T}R-2R
&=\left(n-\frac{2N\mu_2}{T}\right)S
+\frac{2\mu_2-2(n-2+\mu_2)}{T}R\\[3mm]
&=
\left(n-\frac{2N\mu_2}{T}\right)S
 -\frac{2(n-2)}{T}R                                           \\[3mm]
&\ge
\left(n-\frac{2N\mu_2}{T}\right)S
 -\frac{(n-2)(n-\mu_2)}{T}S                                   \\[3mm]
&=
\frac{nT-2N\mu_2-(n-2)(n-\mu_2)}{T}S
=0.
\end{aligned}
\]
Thus the claimed inequality holds in this case.

Now suppose that $2R\ge (n-\mu_2)S$. Then
\begin{align*}
\left(n-\frac{2N\mu_2}{T}\right)S
 +\frac{2\mu_2}{T}R-(n-\mu_2)S
 &=
\Big(n-(n-\mu_2)\Big)S
 -\frac{2N\mu_2}{T}S+\frac{2\mu_2}{T}R                         \\[3mm]
&=
\mu_2 S-\frac{2N\mu_2}{T}S+\frac{2\mu_2}{T}R                   \\[3mm]
&=
\frac{\mu_2}{T}\left(TS-2NS+2R\right)                         \\[3mm]
&=
\frac{\mu_2}{T}\Bigg(2R+\Big[(n-2+\mu_2)-2(n-1)\Big]S\Bigg)\\[3mm]
&=\frac{\mu_2}{T}\Big(2R-(n-\mu_2)S\Big)\ge0.
\end{align*}
This proves the claim.

 \vspace*{3mm}
Since \(g\perp \one\), we have \(\sum_{v_i\in V(G)}\, g_i=0\). We use the standard identity
$$
        \sum_{1\le i<j\le n}(g_i-g_j)^2
        =
        n\sum_{v_i\in V(G)}\,g_i^2-\left(\sum_{v_i\in V(G)}\, g_i\right)^2.
$$
Hence
$$
        \sum_{1\le i<j\le n}(g_i-g_j)^2
        =
        n\sum_{v_i\in V(G)}\,g_i^2
        =
        nS.
$$
The edge sets of $G$ and $\overline G$ partition the edge set of $K_n$. Thus, if
$E_G(g)=\sum\limits_{v_iv_j\in E(G)}(g_i-g_j)^2$, then
$E_G(g)=nS-E_{\overline G}(g)$. By \textbf{Claim 1}, we have
\[
\begin{aligned}
        E_G(g)\ge
        nS-
        \left(n-\frac{2N\mu_2}{T}\right)S
        -\frac{2\mu_2}{T}R                                    =
        \frac{2\mu_2}{T}(NS-R).
\end{aligned}
\]
Since \(G\) and \(\overline G\) are complementary graphs, we have
\(d_G(v_i)+d_{\overline G}(v_i)=N\) for every vertex \(v_i\in V(G)\). Hence
\(d_G(v_i)=N-d_{\overline G}(v_i)\). Therefore, by the definitions of \(S\) and \(R\),
\begin{align*}
        NS-R=
        N\sum_{v_i\in V(G)}\,g_i^2-\sum_{v_i\in V(G)}\, d_{\overline G}(v_i)\,g_i^2 =
        \sum_{v_i\in V(G)}\,\Big(N-d_{\overline G}(v_i)\Big)\,g_i^2       =\sum_{v_i\in V(G)}\,d_G(v_i)\,g_i^2.
\end{align*} 
Therefore
\begin{equation}\label{eq:lmEg-lower-bound}
        E_G(g)
        \ge
        \frac{2\mu_2}{n-2+\mu_2}\sum_{v_i\in V(G)}\,d_G(v_i)\,g_i^2
        \qquad\text{for every }g\perp\one.
\end{equation}

We now pass from ordinary zero-sum vectors to the normalized Laplacian Rayleigh
quotient. Let $f$ be any real-valued function on $V(G)$ such that
$\sum\limits_{v_i\in V(G)}\,d_G(v_i)f_i=0$. Let $\bar f=n^{-1}\sum\limits_{v_i\in V(G)}\,f_i$. Then 
$$n\bar f=\sum\limits_{v_i\in V(G)}\,f_i,~\mbox{ that is, }~\sum\limits_{v_i\in V(G)}\,(f_i-\bar f)=0.$$
Since $\sum\limits_{v_i\in V(G)}\,g_i=0$, we can write $g_i=f_i-\bar f$. Then 
 $$E_G(g)=\sum\limits_{v_iv_j\in E(G)}\,(g_i-g_j)^2=\sum\limits_{v_iv_j\in E(G)}\,(f_i-f_j)^2=E_G(f).$$
Moreover, we have
\begin{align*}
    \sum_{v_i\in V(G)}\,d_G(v_i)\,f_i^2&=\sum_{v_i\in V(G)}\,d_G(v_i)\,(g_i+\bar f)^2\\[3mm]
        &=\sum_{v_i\in V(G)}\,d_G(v_i)\,g_i^2
          +2\bar f\sum_{v_i\in V(G)}\,d_G(v_i)\,g_i+\bar f^{\,2}\sum_{v_i\in V(G)}\,d_G(v_i).
\end{align*}
The condition $\sum_{v_i\in V(G)}\,d_G(v_i)\,f_i=0$ implies
$\sum\limits_{v_i\in V(G)}\,d_G(v_i)\,g_i=-\bar f\sum\limits_i d_G(v_i)$. Consequently,
$$ \sum\limits_{v_i\in V(G)}\,d_G(v_i)f_i^2
        =
        \sum\limits_{v_i\in V(G)}\,d_G(v_i)g_i^2
        -\bar f^{\,2}\sum_{v_i\in V(G)}\,d_G(v_i)
        \le
        \sum\limits_{v_i\in V(G)}\,d_G(v_i)g_i^2.$$
Thus, for every nonzero
function $f$ satisfying $\sum_i d_G(v_i)f_i=0$, by \eqref{eq:lmEg-lower-bound} we get
$$\frac{E_G(f)}{\sum\limits_{v_i\in V(G)}\,d_G(v_i)f_i^2}
        \ge
        \frac{E_G(g)}{\sum\limits_{v_i\in V(G)}\,d_G(v_i)g_i^2}
        \ge
        \frac{2\mu_2}{n-2+\mu_2}.$$
Hence
\[
        \lambda_2(G)
        =
        \min_{\substack{f\not\equiv 0\\ \sum_i d_G(v_i)f_i=0}}
        \frac{E_G(f)}{\sum\limits_{v_i\in V(G)}\,d_G(v_i)f_i^2}
        \ge
        \frac{2\mu_2}{n-2+\mu_2}.
\]
This proves the lemma.
\end{proof}

\section{The cone graph case}

One of the present authors proved the following result as Lemma 3.8 in \cite{DA1} in 2004. Subsequently, in 2013, the same result appeared as the special case of Theorem~8 in Cardoso, de Freitas, Martins, and Robbiano~\cite{CardosoFreitasMartinsRobbiano2013}, corresponding to the choices $H\cong K_2$, $G_1\cong K_1$, and $G_2\cong F$. 

\begin{lemma}{\rm\cite{DA1,CardosoFreitasMartinsRobbiano2013}}\label{lem:cone-spectrum-cited}
Let $F$ be a graph of order $N$, and let
$0=\mu'_1\le \mu'_2\le\cdots\le \mu'_N$ be the Laplacian eigenvalues of $F$.
Then the Laplacian eigenvalues of $K_1\vee F$ are
$$
        0,\quad N+1,\quad 1+\mu'_2,\ldots,1+\mu'_N.
$$
In particular,
$$
        \mu_2(K_1\vee F)=1+\mu'_2.
$$
\end{lemma}

\begin{lemma}{\rm \cite{CAV}} \label{lms1} Let $G\cong K_1\vee 2K_s$ and $n=2s+1$. Then $\lambda_2(G)=\frac{2}{n-1}$.
\end{lemma}

The next lemma is the only place where equality can occur in Theorem~\ref{thm:main}.

\begin{lemma}\label{lem:cone-improved}
Let $F$ be a graph of order $N\ge2$. Then
$$
        \lambda_2(K_1\vee F)\ge \frac{2}{N}.
$$
Moreover, equality holds if and only if $N=2s$ for some positive integer $s$ and
$F \cong 2K_s$.
\end{lemma}

\begin{proof} Let $G\cong K_1\vee F$. With the notation of Lemma~\ref{lem:cone-spectrum-cited}, that lemma gives
   $$\mu_2(G)=1+\mu'_2\ge 1.$$
By Lemma \ref{lem:ordinary-to-normalized}, we obtain
\begin{align}
        \lambda_2(G)  \geq \frac{2\mu_2(G)}{N-1+\mu_2(G)}=\frac{2}{(N-1)/\mu_2(G)+1}\geq \frac{2}{N}.
        \label{eq:comparison_inequality}
\end{align}

It remains to determine the equality case. Suppose that
$\lambda_2(G)=2/N$.
We first observe that equality must hold in \eqref{eq:comparison_inequality}, which means that
 $\mu_2(G)=1$. By $\mu_2(G)=1+\mu'_2$, we have $\mu'_2=0$, and hence $F$ is disconnected.
Moreover, equality must also hold in Lemma \ref{lem:ordinary-to-normalized}.

We next use the equality conditions and the same notation as in Lemma \ref{lem:ordinary-to-normalized}.
Since equality also holds in Lemma~\ref{lem:ordinary-to-normalized},
the equality conditions in that lemma imply that there exists a nonzero vector
\(g\perp \mathbf{1}\) such that
\[
   L_{\overline G}g=Ng,
   \qquad
   g_i=-g_j \quad \text{for every } v_iv_j\in E(\overline G).
\]
The first condition follows from equality in the spectral estimate
\[
   E_{\overline G}(g)=g^T L_{\overline G}g
   \le (n-\mu_2)S.
\]
Thus \(g\) belongs to the eigenspace of \(L_{\overline G}\) corresponding
to the eigenvalue \(n-\mu_2(G)\), which equals \(N\) in the present equality
case. Hence \(L_{\overline G}g=Ng\). The second condition follows from
equality in the estimate
\[
   (g_i-g_j)^2\le 2g_i^2+2g_j^2
\]
on every edge \(v_iv_j\in E(\overline G)\), and this equality holds exactly
when \(g_i=-g_j\).

Let $v_i$ be a vertex with $g_i\ne0$, and put $r_i=d_{\overline{G}}(v_i)$.
From the above, we have
$g_j=-g_i$ for every $v_j\in N_{\overline{G}}(v_i)$. Hence
$$
\begin{aligned}
        \left(L_{\overline{G}}g\right)_i=
        r_i g_i-\sum_{v_j\in N_{\overline{G}}(v_i)}g_j =
        r_i g_i-\sum_{v_j\in N_{\overline{G}}(v_i)}(-g_i) =r_i g_i+r_i g_i = 2r_i g_i.
\end{aligned}
$$
Since $L_{\overline{G}}g=Ng$, we also have
$\left(L_{\overline{G}}g\right)_i=Ng_i$. Hence $2r_i g_i=Ng_i$.
Since $g_i\ne0$, it follows that $r_i=N/2$.
Thus $N$ must be even and we write $N=2s$ and $r_i=s$. Then every vertex corresponding to a nonzero entry of $g$ has degree $s$ in $\overline{G}$. Since $G\cong K_1\vee F$, its complement is
$\overline{G}\cong \overline{F}\cup K_1$. Since $g_i\neq 0$, without loss of generality, we can assume that $g_i>0$ for some vertex $v_i$. Define
$$X=\{v_i\in V(\overline{G}):\,g_i>0\}~\mbox{ and }~Y=\{v_i\in V(\overline{G}):\,g_i<0\}.$$
From the equality conditions established above, every vertex in $X$ has degree $s$ and is adjacent only to vertices in $Y$. Similarly, every vertex in $Y$ has degree $s$ and is adjacent only to vertices in $X$. Consequently,
$$X\cap Y=\emptyset,\,X\cup Y\subseteq V(\overline{F})~\mbox{ with }~|X|\geq s~\mbox{ and }~|Y|\geq s.$$
Thus, $2s\leq |X|+|Y|\leq | V(\overline{F})|=N=2s$. Hence $|X|=s=|Y|$ and $X\cup Y =V(\overline{F})$.
It follows that every vertex of $X$ is adjacent to every vertex of $Y$, while there are no edges within either $X$ or $Y$.
Therefore $\overline F\cong K_{s,s}$, and hence
$F\cong 2K_s$.

Conversely, let $G\cong K_1\vee 2K_s$. Then by Lemma \ref{lms1}, we obtain $\lambda_2(G)=\frac{2}{N}$. Hence the equality holds. This completes the proof.
\end{proof}

\section{Proof of Theorem \ref{thm:main}}

\begin{lemma}\label{lem:disconnected-complement}
Let $G$ be a connected graph of order $n$, and $N=n-1$. If $\ol G$ is disconnected, then
\[
   \lambda_2(G)+\lambda_2(\ol G)\ge \frac{2}{N}.
\]
Moreover, equality holds if and only if $N=2s$ and $G \cong K_1\vee (2K_s)$.
\end{lemma}

\begin{proof}
Since $\ol G$ is disconnected, Lemma~\ref{lem:components} gives $\lambda_2(\ol G)=0$. Thus it suffices to show that $\lambda_2(G)\ge 2/N$ and to determine when equality holds.
Let $C_1,\dots,C_k$ be the components of $\ol G$.
First suppose that $\ol G$ has an isolated vertex. Then we let $G\cong K_1\vee F$
for some graph $F$ of order $N$. By Lemma~\ref{lem:cone-improved},
\[
   \lambda_2(G)\ge \frac{2}{N}
\]
with equality if and only if $F \cong 2K_s$. This gives the required result.

Now suppose that $\ol G$ has no isolated vertex. Then every component of $\ol G$ has order at most $n-2$. This implies that
\begin{equation}\label{eq:max-degree-no-univ}
   d_G(v_i)\le N-1
\end{equation}
Let $f$ be a harmonic eigenfunction corresponding to $\lambda_2(G)$. Let $x$ and $y$ be vertices at which $f$ attains its maximum and minimum values, respectively. Note that $d_G(x,\,y)\leq 2$ as $\overline{G}$ is disconnected. If $xy\in E(G)$, then Lemma~\ref{lem:endpoints} and \eqref{eq:max-degree-no-univ} imply
\[
   \lambda_2(G)
   \ge \frac{1}{d(x)}+\frac{1}{d(y)}
   \ge \frac{2}{N-1}
   > \frac{2}{N}.
\]
Otherwise,  $d_G(x,y)=2$. Then $x$ and $y$ are adjacent in $\ol G$, and so they belong to the same component, say $C$, of $\ol G$. Since $|C|\le n-2$, there are at least two vertices outside $C$. Thus $x$ and $y$ have at least two common neighbors in $G$. By Lemma~\ref{lem:endpoints} with \eqref{eq:max-degree-no-univ},
\[
   \lambda_2(G)
   \ge \frac{c}{\alpha\,d(x)+\beta\,d(y)}
   \ge \frac{2}{N-1}
   > \frac{2}{N}.
\]
This completes the proof.
\end{proof}

\begin{lemma}\label{lem:both-connected-new}
Let $G$ be a graph of order $n\ge 3$, and put $N=n-1$. If both $G$ and
$\overline G$ are connected, then
\[
        \lambda_2(G)+\lambda_2(\overline G)>\frac{2}{N}.
\]
\end{lemma}

\begin{proof}
For simplicity, put $\mu_2=\mu_2(G)$ and
$\overline{\mu}_2=\mu_2(\overline G)$. Since both $G$ and $\overline G$ are
connected, both numbers are positive. By Theorem~\ref{thm:ordinary-NG},
$\mu_2+\overline{\mu}_2\ge1$. Lemma~\ref{lem:ordinary-to-normalized} gives
\begin{equation}
        \lambda_2(G)+\lambda_2(\overline G)
        \ge
        \frac{2\mu_2}{n-2+\mu_2}
        +
        \frac{2\overline{\mu}_2}{n-2+\overline{\mu}_2}.
        \label{eq:sumlowerbound_laplacian}
\end{equation}
It remains to compare the right-hand side with $2/(n-1)$. Set $m=n-2$. A direct
calculation gives
\[
\begin{aligned}
\frac{\mu_2}{m+\mu_2}
 +\frac{\overline{\mu}_2}{m+\overline{\mu}_2}
 -\frac1{m+1}
 =
\frac{m^2(\mu_2+\overline{\mu}_2-1)
      +(2m+1)\mu_2\overline{\mu}_2}
{(m+1)(m+\mu_2)(m+\overline{\mu}_2)}.
\end{aligned}
\]
The first term in the numerator is nonnegative because $\mu_2+\overline{\mu}_2\ge1$, while the second term is strictly positive because $\mu_2>0$ and $\overline{\mu}_2>0$. Hence the difference is positive. Therefore
\[
        \frac{2\mu_2}{n-2+\mu_2}
        +
        \frac{2\overline{\mu}_2}{n-2+\overline{\mu}_2}
        >
        \frac2{n-1}
        =
        \frac2N.
\]
Combining this with \eqref{eq:sumlowerbound_laplacian} gives
\[
        \lambda_2(G)+\lambda_2(\overline G)>\frac2N.
\]
\end{proof}
 \vspace*{3mm}
  \noindent\textbf{Proof of Theorem~\ref{thm:main}.}
 Combining the above two lemmas immediately yields Theorem~\ref{thm:main}.

\section{Concluding remarks}
  In this paper, we obtain a sharp lower bound for $\lambda_2(G)+\lambda_2(\ol G)$ and characterize the extremal graphs (Theorem \ref{thm:main}). As a consequence, this result improves upon Theorems \ref{thm-fkk} and \ref{thm-km}, and settles  Conjecture \ref{conj1} in the case where either $G$ or its complement is disconnected. It remains to prove, for the case where both $G$ and $\overline{G}$ are connected, that
  $$\max\Big\{\lambda_2(G),\,\lambda_2(\ol G)\Big\}>\frac{2}{n-2}.$$
 From another perspective, Theorem \ref{thm:main} characterizes the  minimizers of $\lambda_2(G)+\lambda_2(\ol G)$ among all graphs with odd order. It remains to settle the even-order case. We therefore end the paper with the following conjecture:
\begin{conjecture}
For any positive integer $s$, the graph $K_1\vee (K_{s}\cup K_{s+1})$ uniquely minimizes $\lambda_2(G)+\lambda_2(\ol G)$ over all connected graphs of order $n=2s+2$.
\end{conjecture}

 \vspace*{3mm}

\noindent
{\bf Acknowledgement.} P. Liu is supported by China Scholarship Council. S. Sun is supported by National Natural Science Foundation of China (Grant No. 12271484). K. C. Das is supported by National Research Foundation funded by the Korean government (Grant No. RS-2026-25475577).

\vspace*{3mm}

\noindent
{\bf Declaration of competing interest.} The authors declare that they have no competing financial interests or personal relationships that could have influenced this work.

 \vspace*{3mm}

\noindent
{\bf Data availability.} No data was used for the research described in the article.


\vspace*{3mm}


\begin{thebibliography}{99}

\bibitem{AouchicheHansen}
M. Aouchiche and P. Hansen,
A survey of Nordhaus--Gaddum type relations,
\emph{Discrete Appl. Math.} {\bf 161} (2013) 466--546.

\bibitem{BH}
A. E. Brouwer and W. H. Haemers,
\emph{Spectra of Graphs},
Springer, New York, 2011.

\bibitem{CAV}
M. Cavers,
\emph{The normalized Laplacian matrix and general Randi\'c index of graphs},
PhD dissertation, University of Regina, 2010.


\bibitem{CardosoFreitasMartinsRobbiano2013}
D. M. Cardoso, M. A. A. de Freitas, E. A. Martins, and M. Robbiano,
Spectra of graphs obtained by a generalization of the join graph operation,
\emph{Discrete Math.} \textbf{313} (2013) 733--741.



\bibitem{Chung}
F. R. K. Chung,
\emph{Spectral Graph Theory},
CBMS Regional Conference Series in Mathematics, vol. 92, American Mathematical Society, Providence, RI, 1997.

\bibitem{DA1} K. C. Das, The Laplacian spectrum of a graph, \emph{Comput. Math. Appl.} {\bf 48} (2004) 715--724.

\bibitem{EinollahzadehKarkhaneei2021}
M. Einollahzadeh and M. M. Karkhaneei, On the lower bound of the sum of the algebraic connectivity of a graph and its complement, \emph{J. Combin. Theory Ser. B} \textbf{151} (2021) 235--249.

\bibitem{FKK}
J. N. Faught, M. Kempton, and A. Knudson,
A Nordhaus--Gaddum type problem for the normalized Laplacian spectrum and graph Cheeger constant,
\emph{Appl. Math. Comput.} \textbf{480} (2024) 128920.

\bibitem{HJ}
R. A. Horn and C. R. Johnson,
\emph{Matrix Analysis},
2nd ed.,
Cambridge University Press, Cambridge, 2013.


\bibitem{KM}
S. Kim and N. Madras,
A Nordhaus–Gaddum problem for the spectral gap of a graph,
\emph{J. Graph Theory} {\bf 110} (2) (2025) 132--144.



\bibitem{Merris}
R. Merris,
Laplacian matrices of graphs: a survey,
\emph{Linear Algebra Appl.} {\bf 197--198} (1994) 143--176.


\bibitem{NordhausGaddum}
E. A. Nordhaus and J. W. Gaddum,
On complementary graphs,
\emph{Amer. Math. Monthly} {\bf 63} (1956) 175--177.

\bibitem{SD1} S. Samanta and K. C. Das, \emph{Graph Theory Fundamentals and Applications}, 1st Edition, April 24, 2026, Elsevier. 

\bibitem{West}
D. B. West,
\emph{Introduction to Graph Theory},
Prentice Hall, Upper Saddle River, NJ, 2001.

\bibitem{ZH0} F. Zhang, \emph{Matrix Theory: Basic results and techniques}, Springer-Verlag, New York, 1999.
\end{thebibliography}
\end{document}